\documentclass{amsart}

\newtheorem{thm}{Theorem}[section]
\newtheorem{lemma}{Lemma}[section]

\newtheorem{coro}{Corollary}[section]

\newtheorem{conj}{Conjecture}[section]

\newtheorem{alphthm}{Theorem}              

\newtheorem{alphconj}{Conjecture}            

\newcommand{\lct}{\; \raisebox{-.96ex}{$\stackrel{\textstyle <}{\sim}$} \;}

\newcommand{\mbb}{\mathbb}
\newcommand{\tcd}{\, {\rm d}}

\begin{document}

\title[M-T with weights satisfying dimensionality properties]
{Mizohata-Takeuchi with weights satisfying dimensionality properties}

\author{Bassam Shayya}
\address{Department of Mathematics\\
         American University of Beirut\\
         Beirut\\
         Lebanon}
\email{bshayya@aub.edu.lb}




\begin{abstract}
Suppose $S$ is a compact smooth hypersurface in $\mbb R^n$ with strictly
positive second fundamental form, $E_S$ is the Fourier extension operator
associated with $S$, $w : \mbb R^n \to [0,\infty)$ is Lebesgue measurable, 
and $B_R \subset \mbb R^n$ is a ball of radius $R > 1$. The 
Mizohata-Takeuchi conjecture asserts that $\int_{B_R} |E_Sf(x)|^2 w(x) \tcd 
x \leq C_\epsilon R^\epsilon \big( \sup_T w(T) \big) \| f \|_{L^2(S)}^2$ for 
all $f \in L^2(S)$, where the sup is taken over all tubes 
$T \subset \mbb R^n$ of length $R$ and radius $1$. We study a recent variant 
of this conjecture that takes place in $\mbb R^2$ with $\sup_T w(T)$ 
replaced by $\sup_T w(T)^{1/2}$, where the sup is now taken over all tubes 
of length $R$ and radius $R^{1/2}$, and the weight function $w$ is assumed 
to satisfy the dimensionality property 
$\int_{B(x_0,r) \cap B_R} w(x) \tcd x \leq r$ for all $x_0 \in \mbb R^2$ and
$1 < r \leq R$. This will lead us in a natural way to more general 
formulations that take place in $\mbb R^n$, $n \geq 2$.
\end{abstract}

\maketitle

\section{Introduction}
\label{intro section}

Let $S$ be a compact $C^\infty$ hypersurface in $\mbb R^n$, $n \geq 2$, with 
a strictly positive second fundamental form, and surface measure $\sigma$. 
The Fourier extension operator associated with $S$ is defined as
\begin{displaymath}
E_S f(x) = \widehat{f \! \tcd\sigma}(x)
= \int e^{-2 \pi i x \cdot \xi} f(\xi) \tcd \sigma(\xi)
\end{displaymath}
for $f \in L^1(S) = L^1(\sigma)$.

Let $m \in \{ 0, 1, 2, \dots, n-1 \}$, $R > 1$, and 
$\theta \in \mbb S^{n-1}$. We define $\mbb T(m,R,\theta)$ to be the set of 
all boxes $T \subset \mbb R^n$ that satisfy the following conditions:
\begin{itemize}
\item One side of $T$ is doubly-infinite and parallel to the unit vector 
      $\theta$ (i.e.\ of the form $\{ v + t \theta : t \in \mbb R \}$ for
      some $v \in \mbb R^n$).
\item Each of the remaining $n-1$ sides of $T$ is perpendicular to $\theta$ 
      and has length $1$ or $R^{1/2}$.
\item The number of the sides of $T$ of length $R^{1/2}$ is $m$.
\end{itemize}
Since $\mbb T(0,R,\theta)$ is independent of $R$, we shall often write 
$\mbb T(\theta)$ for $\mbb T(0,R,\theta)$.

Let $w : \mbb R^n \to [0, \infty)$ be a Lebesgue measurable function. For 
$T \in \mbb T(m,R,\theta)$, we write
\begin{displaymath}
w(T) = \int_T w(x) \tcd x.
\end{displaymath}

The following conjecture is a central problem in Fourier restriction theory.

\begin{alphconj}[Mizohata-Takeuchi]
\label{MT conjecture}
Suppose $B_R$ is a ball in $\mbb R^n$ of radius $R > 1$. Then to every 
$\epsilon > 0$ there is a constant $C_\epsilon$ such that
\begin{equation}
\label{MT conj est}
\int_{B_R} |E_S f(x)|^2 w(x) \tcd x \leq C_\epsilon R^\epsilon \Big( 
\sup_{\theta \in \mbb S^{n-1}} \sup_{T \in  \mbb T(\theta)} w(T) \Big) 
\| f \|_{L^2(S)}^2
\end{equation}
for all $f \in L^2(S)=L^2(\sigma)$. 
\end{alphconj}

We note that \eqref{MT conj est} is equivalent to the seemingly stronger
estimate
\begin{displaymath}
\int_{B_R} |E_S f(x)|^2 w(x) \tcd x \leq C_\epsilon R^\epsilon \Big( 
\sup_{\theta \in \mbb S^{n-1}} \sup_{T \in  \mbb T(\theta)} w(T \cap B_R) 
\Big) \| f \|_{L^2(S)}^2
\end{displaymath}
as can be easily seen by replacing $w$ by $\chi_{B_R} \, w$.

The current best known result concerning Conjecture \ref{MT conjecture} was 
proved in \cite{cmh:athird} using the refined decoupling theorem from
\cite{giow:falconer}:
\begin{eqnarray}
\label{CIW MT}
\lefteqn{\int_{B_R} |E_S f(x)|^2 w(x) \tcd x} \\ \nonumber 
& & \leq C_\epsilon R^\epsilon \Big( 
         \sup_{\theta \in \mbb S^{n-1}} \sup_{T \in  \mbb T(n-1,R,\theta)}
         \int_T w(x)^\frac{n+1}{2} \tcd x \Big)^\frac{2}{n+1} 
         \| f \|_{L^2(S)}^2.
\end{eqnarray}
We point the reader's attention that $m = 0$ in \eqref{MT conj est} (recall
that $\mbb T(\theta) = \mbb T(0,R,\theta)$), while $m = n-1$ in 
\eqref{CIW MT}. Since the surface $S$ is compact, we can assume that the 
weight $w$ is constant at unit scale, and it becomes easy to see that 
\eqref{CIW MT} implies \eqref{MT conj est} but with an 
$R^{(n-1)/(n+1)}$-loss:
\begin{equation}
\label{best loss}
\int_{B_R} |E_S f(x)|^2 w(x) \tcd x 
\leq C_\epsilon R^{\frac{n-1}{n+1}+\epsilon} \Big( 
\sup_{\theta \in \mbb S^{n-1}} \sup_{T \in  \mbb T(\theta)} w(T) \Big) 
\| f \|_{L^2(S)}^2.
\end{equation}

Two other recent breakthroughs are \cite{hc:counterexample} and 
\cite{cz:c2category}. The paper \cite{hc:counterexample} proves through a
very interesting counterexample that the estimate \eqref{MT conj est} cannot 
hold without the $R^\epsilon$-loss. Building on this result, the paper 
\cite{cz:c2category} proves that the $R^{(n-1)/(n+1)}$-loss in the estimate 
\eqref{best loss} is essentially sharp if one is working in the $C^2$ 
category. More precisely, the authors of \cite{cz:c2category} showed that to 
every compact $C^k$ hypersurface $\Sigma \subset \mbb R^n$ there is an 
arbitrary small $C^k$ perturbation $\Sigma'$ of $\Sigma$ such that to every 
$(R,\epsilon) \in (1,\infty) \times (0,\infty)$ there are functions 
$f \in L^2(\Sigma')$ and $w : \mbb R^n \to [0,1]$ such that
\begin{equation}
\label{C2 category}
\int_{B_R} |E_{\Sigma'} f(x)|^2 w(x) \tcd x 
\geq C_\epsilon R^{\frac{n-1}{n-1+k}-\epsilon} \Big( 
\sup_{\theta \in \mbb S^{n-1}} \sup_{T \in  \mbb T(\theta)} w(T) \Big) 
\| f \|_{L^2(S)}^2.
\end{equation}
This, of course, proves the existence of a $C^k$ hypersurface $\Sigma'$ in
$\mbb R^n$ with a strictly positive second fundamental form for which
\eqref{C2 category} holds. Also, the exponent of $R$ in \eqref{C2 category} 
becomes $\big( (n-1)/(n+1) \big) -\epsilon$ when $k=2$.

So, one way to measure progress towards solving the Mizohata-Takeuchi 
problem is to prove estimates of the form
\begin{equation}
\label{monitoring R loss}
\int_{B_R} |E_S f(x)|^2 w(x) \tcd x \leq C_\epsilon R^{b+\epsilon} \Big( 
\sup_{\theta \in \mbb S^{n-1}} \sup_{T \in  \mbb T(\theta)} w(T) \Big) 
\| f \|_{L^2(S)}^2
\end{equation}
and monitor how far from $0$ the $b$ in the exponent of $R$ is. Another (of
course, closely related) way is to prove estimates of the form
\begin{equation}
\label{monitoring LS exp}
\int_{B_R} |E_S f(x)|^p w(x) \tcd x 
\leq C_\epsilon R^\epsilon \Big( 
\sup_{\theta \in \mbb S^{n-1}} \sup_{T \in  \mbb T(\theta)} w(T) \Big) 
\| f \|_{L^2(S)}^p
\end{equation}
and monitor how far from $2$ the Lebesgue-space exponent $p$ is. 

We already saw that the best known value of $b$ for which 
\eqref{monitoring R loss} holds is $\! (n-1)/(n+1)$. What about the best 
known value of $p$ for which \eqref{monitoring LS exp} holds? So far, there 
are explicit answers to this question in the literature only in dimension 
$n=2$.

The best known Lebesgue-space exponent for which \eqref{monitoring LS exp}
holds in $\mbb R^2$ is $p=18/5$, as was proved in \cite{sw:L2withApptoLp}. 
An earlier result, see \cite[Equation (10)]{blms12843}, was a global version 
of \eqref{monitoring LS exp} in $\mbb R^2$ for $p > 4$. More precisely, it 
was proved in \cite{blms12843} that for $p > 4$ we have 
\begin{equation}
\label{global in plane}
\int_{\mbb R^2} |E_S f(x)|^p w(x) \tcd x 
\lct \Big( \inf_{\theta \in \mbb S^{n-1}} 
    \sup_{T \in \mbb T(\theta)} w(T) \Big) \| f \|_{L^2(S)}^p
\end{equation}
for all $f \in L^2(S)$. (Notice how $\sup_{\theta \in \mbb S^{n-1}}$ is here 
replaced by $\inf_{\theta \in \mbb S^{n-1}}$.)

Another interesting approach to studying the Mizohata-Takeuchi problem was
developed in \cite{alexortiz} where the factor 
\begin{displaymath}
\sup_{\theta \in \mbb S^{n-1}} \sup_{T \in \mbb T(\theta)} w(T)
\end{displaymath}
in \eqref{MT conj est} got replaced by
\begin{displaymath}
\Big( \sup_{\theta \in \mbb S^{n-1}} \sup_{T \in \mbb T(1,R,\theta)} w(T)
\Big)^\frac{1}{2}
\end{displaymath}
(see \eqref{MT cone est} in Theorem \ref{MT cone} below), and the weight $w$ 
was assumed to be one-dimensional (in the sense that $w$ satisfies 
\eqref{dim cond cone} in Theorem \ref{MT cone} below). 

\begin{alphthm}[\cite{alexortiz}]
\label{MT cone}
Let $E_{\rm Cone}$ be the extension operator associated with the 
$2$-dimenaional cone
\begin{displaymath}
{\rm Cone} = \big\{ (\xi_1, \xi_2, \xi_3) \in \mbb R^3 : 
1 \leq |(\xi_1, \xi_2)| \leq 2 \mbox{ and } \xi_3 = |(\xi_1, \xi_2)| \big\}.
\end{displaymath}
Suppose $B_R$ is a ball in $\mbb R^3$ of radius $R > 1$ and
$w : \mbb R^3 \to [0, \infty)$ is a Lebesgue measurable function that 
satisfies the dimensionality property
\begin{equation}
\label{dim cond cone}
\int_{B(x_0,r) \cap B_R} w(x) \tcd x \leq r \qquad 
\mbox{ for all $x_0 \in \mbb R^3$ and $1 < r \leq R$.}
\end{equation}
Then to every $\epsilon > 0$ there is a constant $C_\epsilon$ such that 
\begin{equation}
\label{MT cone est}
\int_{B_R} |E_{\rm Cone} f(x)|^2 w(x) \tcd x \leq C_\epsilon R^\epsilon 
\Big( \sup_{\theta \in \mbb S^2} \sup_{T \in  \mbb T(1,R,\theta)} w(T) 
\Big)^\frac{1}{2} \| f \|_{L^2({\rm Cone})}^2
\end{equation}
for all $f \in L^2({\rm Cone})$.
\end{alphthm}

Since the behavior of the extension operator of the cone in $\mbb R^3$ is 
closely related to that of the extension operator associated with $S$ in 
$\mbb R^2$, it became natural to ask if \eqref{MT cone est} holds in 
$\mbb R^2$ with $E_{\rm Cone}$ replaced by $E_S$. This was made explicit in 
\cite{xueruiyang} where the following conjecture was stated.

\begin{alphconj}[\cite{xueruiyang}]
\label{dim1 MT}
Suppose $B_R$ is a ball in $\mbb R^2$ of radius $R > 1$  and 
$w : \mbb R^n \to [0, \infty)$ is a Lebesgue measurable function that 
satisfies
\begin{equation}
\label{dim cond plane}
\int_{B(x_0,r) \cap B_R} w(x) \tcd x \leq r \qquad 
\mbox{ for all $x_0 \in \mbb R^2$ and $1 < r \leq R$.}
\end{equation}
Then to every $\epsilon > 0$ there is a constant $C_\epsilon$ such that
\begin{equation}
\label{dim1 MT est}
\int_{B_R} |E_S f(x)|^2 w(x) \tcd x \leq C_\epsilon R^\epsilon 
\Big( \sup_{\theta \in \mbb S^1} \sup_{T \in  \mbb T(1,R,\theta)} w(T) 
\Big)^\frac{1}{2} \| f \|_{L^2(S)}^2
\end{equation}
for all $f \in L^2(S)$.
\end{alphconj} 

We note that Conjecture \ref{dim1 MT} becomes a theorem if 
\eqref{dim cond plane} is replaced by the stronger dimensionality condition
\begin{displaymath}
\int_{B(x_0,r) \cap B_R} w(x) \tcd x \leq r^{1/2} \qquad 
\mbox{ for all $x_0 \in \mbb R^2$ and $1 < r \leq R$.}
\end{displaymath}
This fact is the $n=2$ case of Theorem \ref{class thm} that we state and 
prove in \S \ref{class} below.

A positive sign concerning Conjecture \ref{dim1 MT} also emerged from 
\cite{xueruiyang}:

\begin{alphthm}[\cite{xueruiyang}]
\label{MT exp sum}
Suppose $K \in \mbb N$, $R=K^2$, $B_R$ is a ball in $\mbb R^2$ of radius 
$R$, and $w : \mbb R^2 \to [0,\infty)$ is Lebesgue measurable and satisfies 
$\int_{B_R} w(x) \tcd x \leq R$. Then to every $\epsilon > 0$ there is a 
constant $C_\epsilon$ such that
\begin{eqnarray}
\label{MT exp sum est}
\lefteqn{\int_{B_R} \Big| \sum_{k=1}^K a_k e^{2 \pi i x \cdot \big(
\frac{k}{K}, \frac{k^2}{K^2} \big)} 
\Big|^2 w(x) \tcd x} \\ \nonumber 
& \leq & C_\epsilon R^\epsilon \Big( \sup_{T \in  \mbb T(1,R,(1,0))} w(T)    
         \Big)^\frac{1}{2} R \, \| a_k \|_{\ell^2}^2
\end{eqnarray}
for all $a_1, a_2, \dots, a_K \in \mbb C$.
\end{alphthm}

The exponential sum on the left-hand side of \eqref{MT exp sum est} serves 
as a toy model for understanding $E_S$ when $S$ is the parabola
\begin{displaymath} 
\big\{ (\xi_1, \xi_2) \in \mbb R^2 : 0 \leq \xi_1 \leq 1 \mbox{ and } 
\xi_2 = \xi_1^2 \big\},
\end{displaymath}
and the fact that \eqref{MT exp sum est} holds gives hope for the truth of 
\eqref{dim1 MT est} (at least when $S$ is the parabola).

\section{Statement of results}
\label{results of paper}

The aim of this paper is to achieve some progress towards Conjecture 
\ref{dim1 MT} in the sense described above in \eqref{monitoring LS exp}. 
However, we will be working in a slightly more general setting. Here is our 
first main result.

\begin{thm}
\label{mainjj}
Let $B_R$ be a ball in $\mbb R^n$, $n \geq 2$, of radius $R > 1$;
$m \in \{ 1, 2, \dots, n-1 \}$; and
\begin{equation}
\label{mainjj exponent}
\beta_m = \Big( \frac{m-1}{2m} \Big) (n-1) + 1 \qquad \mbox{ and } \qquad
p_m = 2 + \Big( \frac{2m}{m+1} \Big) \Big( \frac{1}{n-1} \Big).
\end{equation} 
Suppose $w : \mbb R^n \to [0, \infty)$ is a Lebesgue measurable function 
that satisfies
\begin{equation}
\label{dim cond Rn}
\int_{B(x_0,r) \cap B_R} w(x) \tcd x \leq r^{\beta_m} \qquad 
\mbox{ for all $x_0 \in \mbb R^n$ and $1 < r \leq R$.}
\end{equation} 
Then, for $p > p_m$, we have
\begin{equation}
\label{mainjj est}
\int_{B_R} |E_S f(x)|^p w(x) \tcd x \lct 
\Big( \inf_{\theta \in \mbb S^{n-1}} \sup_{T \in  \mbb T(m,R,\theta)} w(T) 
\Big)^\frac{1}{m+1} \| f \|_{L^2(S)}^p
\end{equation}
for all $f \in L^2(S)$.
\end{thm}

The absence of an $R^\epsilon$ factor on the right-hand side of
\eqref{mainjj est} is not a typo; the estimate holds without an 
$R^\epsilon$-loss.

The proof of Theorem \ref{mainjj} will be based on a method that was 
developed in \cite{pems201030} which starts with a weighted restriction 
estimate that holds in low fractal dimensions and then upgrades it to higher 
ones. This method was adapted to the Mizohata-Takeuchi setting in 
\cite{blms12843}. (Recall that \eqref{global in plane} was proved in 
\cite{blms12843}, and notice how in \eqref{mainjj est}, as in 
\eqref{global in plane}, $\sup_{\theta \in \mbb S^{n-1}}$ is replaced by 
$\inf_{\theta \in \mbb S^{n-1}}$.) 

The key to the method of \cite{pems201030} is a dimensional maximal function
that satisfies a monotonicity property. This will be briefly described at 
the start of \S \ref{mainjj proof}. The proof of Theorem \ref{mainjj} will 
be given also in \S \ref{mainjj proof}.

Theorem \ref{mainjj} relates to Conjecture \ref{dim1 MT} when $n = 2$ and 
$m = 1$, in which case $\beta_m = 1$ and $p_m = 3$. Combining 
\eqref{mainjj est} in this case and H\"{o}lder's inequality, we see that 
Theorem \ref{mainjj} has the following corollary.

\begin{coro}
\label{mainjj coro}
Suppose $B_R$ is a ball in $\mbb R^2$ of radius $R > 1$  and 
$w : \mbb R^2 \to [0, \infty)$ is a Lebesgue measurable function that 
satisfies {\rm \eqref{dim cond plane}}. Then to every $\epsilon > 0$ there 
is a constant $C_\epsilon$ such that
\begin{displaymath}
\int_{B_R} |E_S f(x)|^3 w(x) \tcd x \leq C_\epsilon R^\epsilon 
\Big( \inf_{\theta \in \mbb S^1} \sup_{T \in  \mbb T(1,R,\theta)} w(T) 
\Big)^\frac{1}{2} \| f \|_{L^2(S)}^3
\end{displaymath}
for all $f \in L^2(S)$.
\end{coro}

Also, Theorem \ref{mainjj} relates to Theorem \ref{MT cone} (but with $E_S$
in place of $E_{\rm Cone}$) when $n = 3$ and $m = 1$, in which case 
$\beta_m = 1$ and $p_m = 5/2$. Combining \eqref{mainjj est} in this case and 
H\"{o}lder's inequality, we see that Theorem \ref{mainjj} also has the 
following corollary. 

\begin{coro}
\label{mainjj cone}
Suppose $B_R$ is a ball in $\mbb R^3$ of radius $R > 1$  and 
$w : \mbb R^3 \to [0, \infty)$ is a Lebesgue measurable function that 
satisfies {\rm \eqref{dim cond cone}}. Then to every $\epsilon > 0$ there is 
a constant $C_\epsilon$ such that
\begin{displaymath}
\int_{B_R} |E_S f(x)|^{5/2} w(x) \tcd x \leq C_\epsilon R^\epsilon 
\Big( \inf_{\theta \in \mbb S^1} \sup_{T \in  \mbb T(1,R,\theta)} w(T) 
\Big)^\frac{1}{2} \| f \|_{L^2(S)}^\frac{5}{2}
\end{displaymath}
for all $f \in L^2(S)$.
\end{coro}

If we remove the dimensionality condition \eqref{dim cond Rn} on the weight 
$w$, then a simple Knapp example argument shows that the Lebesgue-space 
exponent $p_m$ in \eqref{mainjj exponent} is sharp. With the dimensionality 
condition, however, Theorem \ref{MT exp sum} suggests that this exponent is 
not sharp (at least when $n = 2$, $m = 1$, and $S$ is the parabola). 

Motivated by Theorem \ref{mainjj} and the discussion we carried leading to 
and around it, we are led to formulate the following conjecture.

\begin{conj}
\label{new MT}
Suppose $n \geq 2$, $w$ is a non-negative Lebesgue measurable function on 
$\mbb R^n$, $m \in \{ 0, 1, \dots, n-1 \}$, and
\begin{displaymath}
p_m = 2 + \Big( \frac{2m}{m+1} \Big) \Big( \frac{1}{n-1} \Big).
\end{displaymath}
Then to every $\epsilon > 0$ there is a constant $C_\epsilon$ such that
\begin{equation}
\label{new MT est}
\int_{B_R} |E_S f(x)|^{p_m} w(x) \tcd x \leq C_\epsilon R^\epsilon 
\Big( \sup_{\theta \in \mbb S^{n-1}} \sup_{T \in  \mbb T(m,R,\theta)} w(T) 
\Big)^\frac{1}{m+1} \| f \|_{L^2(S)}^{p_m}
\end{equation}
for all $f \in L^2(S)$ and every ball $B_R \subset \mbb R^n$ of radius 
$R > 1$.
\end{conj} 

We note that Conjecture \ref{MT conjecture} (i.e.\ the Mizohata-Takeuchi
conjecture) is the case $m = 0$ of Conjecture \ref{new MT}. 

Theorem \ref{mainjj} and H\"{o}lder's inequality tell us that if $m > 0$ and 
$w$ satisfies \eqref{dim cond Rn}, then \eqref{new MT est} is true. 
Conjecture \ref{new MT} asserts that this should remain the case even if we 
remove the assumption \eqref{dim cond Rn}. 

Unfortunately, there does not appear to be, at this point in time, a 
dimensionality condition (such as \eqref{dim cond Rn}) that one can impose 
on $w$ in the case $m = 0$ (when Conjecture \ref{new MT} becomes Conjecture 
\ref{MT conjecture}) to improve on the results that  one already has for 
general weights.

As we mentioned above, a standard Knapp example argument shows that the 
exponent $p_m$ in \eqref{new MT est} is sharp. 

We have so far described the contents of \S \ref{mainjj proof}: the proof of 
Theorem \ref{mainjj} and the dimensional maximal function needed for it.

In the last section of the paper, \S \ref{class}, we use the estimate 
\eqref{CIW MT} from \cite{cmh:athird} to find a non-trivial class of weights 
$w$ that satisfy \eqref{dim cond plane} for which Conjecture \ref{dim1 MT} 
is true. 

Our work in \S \ref{class} will lead in a natural way to one more result, 
Theorem \ref{class thm}, that was mentioned before in the paragraph that
followed the statement of Conjecture \ref{dim1 MT} in \S \ref{intro section} 
above.

\section{A dimensional maximal function and the proof of Theorem 
\ref{mainjj}} \label{mainjj proof}

For $0 < \alpha \leq n$ and Lebesgue measurable functions 
$H: \mbb R^n \to [0,1]$, we define
\begin{equation}
\label{def of Bdim}
A_\alpha(H)= \inf \Big\{ C : \int_{B(x_0,r)} \!\!\!\!\!\!\!\!\!\!\!\! H(x) 
\tcd x \leq C \, r^\alpha \mbox{ for all } x_0 \in \mbb R^n 
                          \mbox{ and } r > 1 \Big\}.
\end{equation}
We say $H$ is a {\it weight on $\mbb R^n$ of fractal dimension} $\alpha$ if 
$A_\alpha(H) < \infty$. 

We begin this section by discussing the following situation. Suppose 
$X \subset \mbb R^n$ is Lebesgue measurable, $0 < \beta < \alpha \leq n$, 
and we know that the weighted restriction estimate 
\begin{equation}
\label{weighted est at low dim beta}
\int_X |E_S f(x)|^{q(\beta)} H(x) \tcd x 
\leq C A_\beta(H) \| f \|_{L^2(S)}^{q(\beta)}
\end{equation}
holds for all functions $f \in L^2(S)$ and weights $H$ on $\mbb R^n$ of
fractal dimension $\beta$, where $0 < q(\beta) < \infty$ is some exponent. 
We would like to see if there is an exponent $p$ for which the weighted 
restriction estimate 
\begin{equation}
\label{weighted est at high dim alpha}
\int_X |E_S f(x)|^p H(x) \tcd x \leq C' A_\alpha(H) \| f \|_{L^2(S)}^p
\end{equation}
holds for all functions $f \in L^2(S)$ and weights $H$ on $\mbb R^n$ of
fractal dimension $\alpha$.

As was mentioned in the second paragraph following the statement of Theorem
\ref{mainjj}, this issue was studied and resolved in \cite{pems201030} by 
considering a dimensional maximal function that is defined for non-negative 
Lebesgue measurable functions $F$ on $\mbb R^n$ and $\alpha \in (0,n]$ by 
\begin{equation}
\label{def of dim max function}
MF(\alpha) = \Big( 
\sup_H \frac{1}{A_\alpha(H)} \int F(x)^\alpha H(x) \tcd x \Big)^{1/\alpha},
\end{equation}
where $H$ ranges over all non-zero weights on $\mbb R^n$ of fractal 
dimension $\alpha$, and proving that $MF$ satisfies the monotonicity 
property
\begin{equation}
\label{monotonicity of MF}
MF(\alpha) \leq MF(\beta)
\end{equation}
(see \cite[Theorem 1.1]{pems201030}). Here is how \eqref{monotonicity of MF} 
allows us to move from \eqref{weighted est at low dim beta} to 
\eqref{weighted est at high dim alpha}.

Letting 
\begin{displaymath}
F(x) = \chi_K(x) \, |E_S f(x)|^{q(\beta)/\beta} \, 
       \| f \|_{L^2(S)}^{-q(\beta)/\beta},
\end{displaymath}
\eqref{weighted est at low dim beta} tells us that 
$MF(\beta) \leq C^{1/\beta}$. By \eqref{monotonicity of MF}, it follows that 
$MF(\alpha) \leq C^{1/\beta}$, which implies that 
\eqref{weighted est at high dim alpha} holds with $C' = C^{\alpha/\beta}$
and for
\begin{equation}
\label{range of p}
p \geq \frac{\alpha}{\beta} \, q(\beta).
\end{equation} 

Using the decay estimate $|\widehat{\sigma}(x)| \lct |x|^{-(n-1)/2}$ for all 
$x \in \mbb R^n \setminus B(0,1)$ (recall that 
$E_S f = \widehat{f \! \tcd \sigma}$), it was proved in 
\cite[Proposition 6.1]{pems201030} that \eqref{weighted est at low dim beta} 
holds in the regime $0 < \beta < (n-1)/2$ with $X = \mbb R^n$ and for
$q(\beta) > 2$. Combined with \eqref{range of p}, this led to the following
result.

\begin{alphthm}[{\cite[Theorem 2.1]{pems201030}}]
\label{low fractal dim}
Suppose
\begin{equation}
\label{range of alpha}
\frac{n-1}{2} \leq \alpha \leq \frac{n}{2} \qquad \mbox{ and } \qquad
p > \frac{4 \alpha}{n-1}.
\end{equation}
Then
\begin{equation}
\label{starh}
\int_{\mbb R^n} |E_S f(x)|^p H(x) \tcd x 
\lct A_\alpha(H) \, \| f \|_{L^2(S)}^p 
\end{equation}
for all functions $f \in L^2(S)$ and weights $H$ on $\mbb R^n$ of fractal 
dimension $\alpha$.
\end{alphthm}

The function $w$ in Theorem \ref{mainjj} is given to satisfy 
\eqref{dim cond Rn} but is not necessarily a weight on $\mbb R^n$ of fractal 
dimension $\beta_m$ according to our definition, because, unlike the 
function $H$ in \eqref{def of Bdim} whose range is contained in the interval 
$[0,1]$, the range of $w$ is in $[0,\infty)$. (Less importantly, in 
\eqref{dim cond Rn} we integrate over $B(x_0,r) \cap B_R$ instead of 
$B(x_0,r)$, and the radius $r$ is restricted to the range $1 < r \leq R$ 
instead of $r > 1$.) And, even if we modify the conditions on $w$ in the 
statement of Theorem \ref{mainjj} to make it indeed a weight on $\mbb R^n$ 
of fractal dimension $\beta_m$, pretend that $\beta_m$ satisfies the first 
inequality in \eqref{range of alpha}, and apply \eqref{starh} with $H$ 
replaced by $w$, then the resulting estimate will not be at all 
satisfactory, because it will neither hold in the desired $p > p_m$ range of 
Lebesgue-space exponents nor will it have the desired 
$\big( \inf_{\theta \in \mbb S^{n-1}} \sup_{T \in \mbb T(m,R,\theta)} w(T) 
\big)^{1/(m+1)}$ factor on the right-hand side. So, some work has to be done 
before we can go ahead and use Theorem \ref{low fractal dim}. This is the 
goal of the next lemma.

\begin{lemma}
\label{geom lemma}
Let $n \geq 2$, $0 < \beta \leq n$, $m \in \{ 1, 2, \dots, n-1 \}$, and 
$R > 1$. Suppose that $H$ is a weight on $\mbb R^n$ of fractal dimension 
$\beta$, and $H$ vanishes outside some ball ${\mathcal B} \subset \mbb R^n$ 
of radius $R$. Then $H$ is a weight on $\mbb R^n$ of fractal dimension 
\begin{displaymath}
\alpha = \frac{m}{m+1} \beta + \frac{1}{m+1} \Big( n- 1 - \frac{m}{2} \Big) 
\end{displaymath}
and
\begin{displaymath}
A_\alpha(H) \lct A_\beta(H)^\frac{m}{m+1} 
\Big( \inf_{\theta \in \mbb S^{n-1}} \sup_{T \in \mbb T(m,R,\theta)} H(T) 
\Big)^\frac{1}{m+1}.
\end{displaymath}
\end{lemma}

\begin{proof}
For each $r > 1$, we let $\mbb T_r(\theta)$ be a countable subset of 
$\mbb T(m,r,\theta)$ whose elements form a finitely overlapping cover of 
$\mbb R^n$.

We have
\begin{equation}
\label{H of dim beta}
\int_{B(x_0,r)} H(x) \tcd x \leq A_\beta(H) \, r^\beta
\end{equation}
for all $x_0 \in \mbb R^n$ and $r > 1$, and we are given that 
$A_\beta(H) < \infty$.

We need to show that
\begin{equation}
\label{H of dim alpha}
\int_{B(x_0,r)} H(x) \tcd x \lct A_\beta(H)^\frac{m}{m+1} 
\Big( \sup_{T \in \mbb T(m,R,\theta)} H(T) \Big)^\frac{1}{m+1} \, r^\alpha
\end{equation}
for all $x_0 \in \mbb R^n$ and $r > 1$.

We start by showing that
\begin{equation}
\label{induced dim}
\int_{B(x_0,r)} H(x) \tcd x \lct 
\Big( \sup_{T \in \mbb T(m,R,\theta)} H(T) \Big) \, r^{n-1-(m/2)}
\end{equation}
for all $x_0 \in \mbb R^n$ and $r > 1$. We consider two cases.

\underline{Case 1:} $1 < r \leq R$. Since the members of $\mbb T_r(\theta)$ 
are finitely overlapping and  $H$ vanishes outside the ball ${\mathcal B}$ 
(whose radius is $R$), we have
\begin{eqnarray*}
\int_{B(x_0,r)} H(x) \tcd x 
& \lct & \sum_{T \in \mbb T_r(\theta)} \int_{B(x_0,r) \cap T} H(x) \tcd x \\
& \leq & \Big( \sup_{T \in \mbb T_r(\theta)} H(T \cap {\mathcal B}) \Big)
     \Big( \# \big\{ T \in \mbb T_r(\theta) : B(x_0,r) \cap T \not= 
     \emptyset \big\} \Big) \\
& \lct & \Big( \sup_{T \in \mbb T(m,R,\theta)} H(T) \Big) \, r^{n-1-(m/2)}.
\end{eqnarray*}

\underline{Case 2:} $r \geq R$. Since $H$ vanishes outside ${\mathcal B}$, 
we have
\begin{eqnarray*}
\int_{B(x_0,r)} H(x) \tcd x 
& \leq & \int_{\mathcal B} H(x) \tcd x \\
& \lct & \sum_{T \in \mbb T_R(\theta)} \int_{T \cap {\mathcal B}} H(x) 
       \tcd x \\
& \leq & \Big( \sup_{T \in \mbb T_R(\theta)} H(T) \Big)
      \Big( \# \big\{ T \in \mbb T_R(\theta) : T \cap {\mathcal B} \not= 
      \emptyset \big\} \Big) \\
& \lct & \Big( \sup_{T \in \mbb T(m,R,\theta)} H(T) \Big) R^{n-1-(m/2)} \\
& \leq & \Big( \sup_{T \in \mbb T(m,R,\theta)} H(T) \Big) \, r^{n-1-(m/2)}.
\end{eqnarray*}

Therefore, \eqref{induced dim} is true.

Therefore, by \eqref{H of dim beta} and \eqref{induced dim}, 
\begin{eqnarray*}
\int_{B(x_0,r)} H(x) \tcd x 
& = & \Big( \int_{B(x_0,r)} H(x) \tcd x \Big)^\frac{m}{m+1} 
      \Big( \int_{B(x_0,r)} H(x) \tcd x \Big)^\frac{1}{m+1}\\
& \lct & A_\alpha(H)^\frac{m}{m+1} \Big( \sup_{T \in \mbb T(m,R,\theta)} 
         H(T) \Big)^\frac{1}{m+1} \, r^\alpha,  
\end{eqnarray*}
which proves \eqref{H of dim alpha}, and hence the lemma.
\end{proof}

We are now in good shape to prove Theorem \ref{mainjj}.

\begin{proof}[Proof of Theorem \ref{mainjj}]
For $N \in \mbb N$, we define the function $H_N : \mbb R^n \to [0,1]$ by
\begin{displaymath}
H_N(x) = \chi_{ B_R \cap \{ w \leq N \}}(x) \frac{w(x)}{N}.
\end{displaymath}
Let $x_0 \in \mbb R^n$. By \eqref{dim cond Rn} we have
\begin{displaymath}
\int_{B(x_0,r)} H_N(x) \tcd x 
\leq \int_{B(x_0,r) \cap B_R} \frac{w(x)}{N} \tcd x \leq N^{-1} r^{\beta_m}
\end{displaymath}
if $1 < r \leq R$, and
\begin{displaymath}
\int_{B(x_0,r)} H_N(x) \tcd x \leq \int_{B_R} \frac{w(x)}{N} \tcd x
\leq N^{-1} R^{\beta_m} \leq N^{-1} r^{\beta_m}
\end{displaymath}
if $r \geq R$. Thus $H_N$ is a weight on $\mbb R^n$ of fractal dimension 
$\beta_m$, and $A_{\beta_m}(H_N) \leq N^{-1}$. Applying Lemma 
\ref{geom lemma} with $H = H_N$ and ${\mathcal B} = B_R$, we conclude that
$H_N$ is a weight on $\mbb R^n$ of fractal dimension
\begin{displaymath}
\alpha_m 
= \frac{m}{m+1} \beta_m + \frac{1}{m+1} \Big( n- 1 - \frac{m}{2} \Big)
= \frac{n-1}{2} + \frac{m}{2(m+1)}
\end{displaymath}
and
\begin{eqnarray*}
A_{\alpha_m}(H_N)  \!\!\!\!
& \lct & \!\!\!\! A_{\beta_m}(H_N)^\frac{m}{m+1} 
         \Big( \inf_{\theta \in \mbb S^{n-1}} 
         \sup_{T \in \mbb T(m,R,\theta)} H_N(T) \Big)^\frac{1}{m+1} \\
& \leq & \!\!\!\! N^\frac{-m}{m+1} \Big( \inf_{\theta \in \mbb S^{n-1}} 
         \sup_{T \in \mbb T(m,R,\theta)} H_N(T) \Big)^\frac{1}{m+1}.
\end{eqnarray*}
Clearly, $\alpha_m$ belongs to the range of $\alpha$ given in 
\eqref{range of alpha}, so Theorem \ref{low fractal dim} tells us that for
\begin{displaymath}
p > \frac{4 \alpha_m}{n-1} 
= 2 + \Big( \frac{2m}{m+1} \Big) \Big( \frac{1}{n-1} \Big) = p_m
\end{displaymath}
we have
\begin{eqnarray*}
\int_{B_R} |E_S f(x)|^p H_N(x) \tcd x \!\!\!\!
& \lct & \!\!\!\! A_{\alpha_m}(H_N) \, \| f \|_{L^2(S)}^p \\
& \lct & \!\!\!\! N^\frac{-m}{m+1} \Big( \inf_{\theta \in \mbb S^{n-1}} 
         \sup_{T \in \mbb T(m,R,\theta)} H_N(T) \Big)^\frac{1}{m+1}
         \, \| f \|_{L^2(S)}^p,
\end{eqnarray*}
so that
\begin{displaymath}
\int_{B_R} |E_S f(x)|^p \, \chi_{\{ w \leq N \}}(x) \frac{w(x)}{N} \tcd x 
\lct N^\frac{-m}{m+1} \Big( \inf_{\theta \in \mbb S^{n-1}} 
     \sup_{T \in \mbb T(m,R,\theta)} \frac{w(T)}{N} \Big)^\frac{1}{m+1}
     \, \| f \|_{L^2(S)}^p,
\end{displaymath}
so that
\begin{displaymath}
\int_{B_R} |E_S f(x)|^p \, \chi_{\{ w \leq N \}}(x) w(x) \tcd x 
\lct \Big( \inf_{\theta \in \mbb S^{n-1}} 
     \sup_{T \in \mbb T(m,R,\theta)} w(T) \Big)^\frac{1}{m+1}
     \, \| f \|_{L^2(S)}^p.
\end{displaymath}

Therefore, letting $N \to \infty$ and using Lebesgue's monotone convergence 
theorem, we get 
\begin{displaymath}
\int_{B_R} |E_S f(x)|^p \, w(x) \tcd x 
\lct \Big( \inf_{\theta \in \mbb S^{n-1}} 
     \sup_{T \in \mbb T(m,R,\theta)} w(T) \Big)^\frac{1}{m+1}
     \, \| f \|_{L^2(S)}^p
\end{displaymath}
for all $f \in L^2(S)$, which is \eqref{mainjj est}.
\end{proof}

\section{A class of weights for which Conjecture \ref{dim1 MT} is true}
\label{class}

We are going to work in $\mbb R^n$, $n \geq 2$, and obtain an estimate that
holds for a class $\Lambda_n$ of one-dimensional weights which will coincide
with \eqref{dim1 MT est} when $n=2$ and $w \in \Lambda_2$.

Throughout this paper, and as was defined in the first paragraph of \S
\ref{intro section}, $E_S$ is the extension operator associated with a 
compact $C^\infty$ hypersurface in $\mbb R^n$. We now let $\Sigma$ be 
another such hypersurface, $E_\Sigma$ the extension operator associated with 
$\Sigma$, and define
\begin{displaymath}
\Lambda_n = \big\{ w : \mbb R^n \to [0,\infty) : 
w(x) = |E_\Sigma \, g(x)|^2 \| g \|_{L^2(\Sigma)}^{-2} 
\mbox{ for some non-zero } g \in L^2(\Sigma) \big\}.
\end{displaymath}
The Agmon-H\"{o}rmander trace inequality tells us that
\begin{equation}
\label{Agmon-Hormander}
\int_{B_R} |E_\Sigma \, g(x)|^2 \tcd x \lct R \, \| g \|_{L^2(\Sigma)}^2
\end{equation}
for all $g \in L^2(\Sigma)$, so
\begin{equation}
\label{class dim cond}
\int_{B(x_0, r)} w(x) \tcd x \lct r 
\qquad \mbox{ for all $x_0 \in \mbb R^n$ and $r > 1$},
\end{equation}
and so every $w \in \Lambda_n$ is a one-dimensional weight. Since
$|E_\Sigma \, g(x)| \lct \| g \|_{L^1(\Sigma)}$ for all $x \in \mbb R^n$, we
also have
\begin{equation}
\label{boundedness of w}
\| w \|_{L^\infty(\mbb R^n)} \lct 1 
\qquad \mbox{ for all $w \in \Lambda_n$.}
\end{equation}

In addition to \eqref{Agmon-Hormander}, showing that Conjecture 
\ref{dim1 MT} is true whenever $w \in \Lambda_2$ requires two other main
components. The first is the Carbery-Iliopoulou-Wang inequality 
\eqref{CIW MT} (from \cite{cmh:athird}):
\begin{displaymath}
\int_{B_R} |E_S f(x)|^2 w(x) \tcd x
\leq C_\epsilon R^\epsilon \Big( 
         \sup_{\theta \in \mbb S^{n-1}} \sup_{T \in  \mbb T(n-1,R,\theta)}
         \int_T w(x)^\frac{n+1}{2} \tcd x \Big)^\frac{2}{n+1} 
         \| f \|_{L^2(S)}^2 
\end{displaymath} 
for all $f \in L^2(S)$. The second is the (non-endpoint) Stein-Tomas 
inequality:
\begin{equation}
\label{Stein-Tomas}
\int_{B_R} |E_\Sigma \, g(x)|^{2(n+1)/(n-1)} \tcd x 
\leq C_\epsilon R^\epsilon \| g \|_{L^2(\Sigma)}^{2(n+1)/(n-1)}
\end{equation}
for all $g \in L^2(\Sigma)$. (We do not need the full strength of the
Stein-Tomas inequality here because of the already existing 
$R^\epsilon$-loss in \eqref{CIW MT}.) 

Now, by H\"{o}lder's inequality, 
\begin{eqnarray*}
\Big( \int_T w(x)^\frac{n+1}{2} \tcd x \Big)^\frac{2}{n+1} 
& = & \Big( \int_T w(x)^\frac{(n+1)(n-2)}{2n} w(x)^\frac{n+1}{2n} 
      w(x)^\frac{n+1}{2n} \tcd x \Big)^\frac{2}{n+1} \\
& \leq & \| w \|_{L^\infty(\mbb R^n)}^\frac{n-2}{n} \Big( \int_T w(x) \tcd x 
         \Big)^\frac{1}{n} \Big( \int_T w(x)^\frac{n+1}{n-1} \tcd x 
         \Big)^\frac{n-1}{n(n+1)} \\
& \leq & \| w \|_{L^\infty(\mbb R^n)}^\frac{n-2}{n} 
         \Big( \int_T w(x) \tcd x \Big)^\frac{1}{n}
         \| w \|_{L^{2(n+1)/(n-1)}(B_R)}^\frac{2}{n}, 
\end{eqnarray*} 
and, by \eqref{Stein-Tomas},
\begin{equation}
\label{Stein-Tomas rewrite}
\| w \|_{L^{2(n+1)/(n-1)}(B_R)} \leq C_\epsilon R^\epsilon
\qquad \mbox{ for all $w \in \Lambda_n$,}
\end{equation}
so
\begin{displaymath}
\Big( \int_T w(x)^\frac{n+1}{2} \tcd x \Big)^\frac{2}{n+1}
\leq C_\epsilon R^\epsilon \Big( \int_T w(x) \tcd x \Big)^\frac{1}{n}
\end{displaymath} 
for all $w \in \Lambda_n$, where we have also used \eqref{boundedness of w}.
Inserting this back in the Carbery-Iliopoulou-Wang inequality 
\eqref{CIW MT}, we see that
\begin{equation}
\label{class est in Rn}
\int_{B_R} |E_S f(x)|^2 w(x) \tcd x
\leq C_\epsilon R^\epsilon \Big( 
         \sup_{\theta \in \mbb S^{n-1}} \sup_{T \in  \mbb T(n-1,R,\theta)}
         \int_T w(x) \tcd x \Big)^\frac{1}{n} \| f \|_{L^2(S)}^2 
\end{equation} 
for all $f \in L^2(S)$ and $w \in \Lambda_n$. 

In dimension $n=2$, \eqref{class est in Rn} becomes
\begin{equation}
\label{class main est}
\int_{B_R} |E_S f(x)|^2 w(x) \tcd x
\leq C_\epsilon R^\epsilon \Big( 
         \sup_{\theta \in \mbb S^1} \sup_{T \in  \mbb T(1,R,\theta)}
         \int_T w(x) \tcd x \Big)^\frac{1}{2} \| f \|_{L^2(S)}^2 
\end{equation} 
for all $f \in L^2(S)$ and $w \in \Lambda_2$, which coincides with the 
assertion of Conjecture \ref{dim1 MT}.

The estimate \eqref{class est in Rn} is not as impressive in dimensions
$n \geq 3$, because we can show that it holds in those dimensions for a much 
larger class of weights than $\Lambda_n$. This is the subject of Theorem 
\ref{class thm} that we state and prove at the end of this section. For now, 
and in the hope of understanding Conjecture \ref{dim1 MT} a little better, 
we would like to discuss the following question: Where did the 
dimensionality of the weight (i.e.\ \eqref{class dim cond}) play a role in 
the proof of \eqref{class main est}?

The answer is: Stein-Tomas. In fact, in dimension $n=2$, the non-endpoint
version of Stein-Tomas follows from Theorem \ref{low fractal dim} and
\eqref{Agmon-Hormander}. To see this, let $g \in L^2(\Sigma)$ be a non-zero
function and define the function $H : \mbb R^2 \to [0,1]$ by
\begin{displaymath}
H(x) = C_\Sigma \; |E_\Sigma \, g(x)|^2 \, \| g \|_{L^2(\Sigma)}^{-2},
\end{displaymath}
where $C_\Sigma$ is a constant that only depends on $\Sigma$ and is chosen
to guarantee that $\| H \|_{L^\infty(\mbb R^n)} \leq 1$. Then 
\eqref{Agmon-Hormander} tells us that $H$ is a weight on $\mbb R^2$ of
fractal dimension $\alpha = 1$ and $A_1(H) \lct 1$. Applying Theorem
\ref{low fractal dim} in dimension $n= 2$, we see that, for $p > 4$, we have
\begin{displaymath}
\int_{\mbb R^2} |E_\Sigma \, h(x)|^p H(x) \tcd x 
\lct \| h \|_{L^2(\Sigma)}^p,
\end{displaymath}
so that
\begin{displaymath}
\int_{\mbb R^2} |E_\Sigma \, h(x)|^p \, |E_\Sigma \, g(x)|^2 \tcd x 
\lct \| h \|_{L^2(\Sigma)}^p \| g \|_{L^2(\Sigma)}^2
\end{displaymath}
for all $h \in L^2(\Sigma)$. In particular, taking $h=g$, we see that, for
$q := p + 2 > 6$, we have
\begin{displaymath}
\int_{\mbb R^2} |E_\Sigma \, g(x)|^q \tcd x \lct \| g \|_{L^2(\Sigma)}^q
\end{displaymath}
for all  $g \in L^2(\Sigma)$, which is the non-endpoint version of
Stein-Tomas that implies \eqref{Stein-Tomas}.

As we mentioned above, we end this section with the following theorem that
shows that \eqref{class est in Rn} holds in dimensions $n \geq 3$ for a 
class of weights that is much larger than $\Lambda_n$. 

We note that Theorem \ref{class thm} in dimension $n=2$ shows that 
Conjecture \ref{dim1 MT} is true for $1/2$-dimensional weights.

\begin{thm}
\label{class thm}
Suppose $n \geq 2$, $B_R$ is a ball in $\mbb R^n$ of radius $R > 1$, 
and $w : \mbb R^n \to [0, \infty)$ is a Lebesgue measurable function that 
satisfies
\begin{equation}
\label{class thm dim cond}
\int_{B(x_0,r) \cap B_R} w(x) \tcd x \leq r^{(n-1)/2} \qquad 
\mbox{ for all $x_0 \in \mbb R^n$ and $1 < r \leq R$.}
\end{equation} 
Then, for $p > 2$, we have
\begin{equation}
\label{class thm est}
\int_{B_R} |E_S f(x)|^p w(x) \tcd x 
\lct \Big( \inf_{\theta \in \mbb S^{n-1}} \sup_{T \in  \mbb T(n-1,R,\theta)} 
           w(T) \Big)^\frac{1}{n} \| f \|_{L^2(S)}^p
\end{equation}
for all $f \in L^2(S)$.
\end{thm}

\begin{proof}
We follow the proof of Theorem \ref{mainjj}. For $N \in \mbb N$, we define 
the function $H_N : \mbb R^n \to [0,1]$ by
\begin{displaymath}
H_N(x) = \chi_{\{ w \leq N \} \cap B_R}(x) \frac{w(x)}{N}.
\end{displaymath}
Let $x_0 \in \mbb R^n$. By \eqref{class thm dim cond} we have
\begin{displaymath}
\int_{B(x_0,r)} H_N(x) \tcd x 
\leq \int_{B(x_0,r) \cap B_R} \frac{w(x)}{N} \tcd x \leq N^{-1} r^{(n-1)/2}
\end{displaymath}
if $1 < r \leq R$, and
\begin{displaymath}
\int_{B(x_0,r)} H_N(x) \tcd x \leq \int_{B_R} \frac{w(x)}{N} \tcd x
\leq N^{-1} R^{(n-1)/2} \leq N^{-1} r^{(n-1)/2}
\end{displaymath}
if $r \geq R$. Thus $H_N$ is a weight on $\mbb R^n$ of fractal dimension 
$(n-1)/2$, and $A_{(n-1)/2}(H_N) \leq N^{-1}$. Applying Lemma 
\ref{geom lemma} with $H = H_N$ and ${\mathcal B} = B_R$ and $m = n-1$, we 
see that $H_N$ is a weight on $\mbb R^n$ of fractal dimension
\begin{displaymath}
\alpha
= \frac{n-1}{n} \Big( \frac{n-1}{2} \Big) 
+ \frac{1}{n} \Big( n- 1 - \frac{n-1}{2} \Big) = \frac{n-1}{2}
\end{displaymath}
and
\begin{eqnarray*}
A_\alpha(H_N)  \!\!\!\!
& \lct & \!\!\!\! A_{(n-1)/2}(H_N)^\frac{n-1}{n} 
         \Big( \inf_{\theta \in \mbb S^{n-1}} 
         \sup_{T \in \mbb T(n-1,R,\theta)} H_N(T) \Big)^\frac{1}{n} \\
& \leq & \!\!\!\! N^\frac{-(n-1)}{n} \Big( \inf_{\theta \in \mbb S^{n-1}} 
         \sup_{T \in \mbb T(n-1,R,\theta)} H_N(T) \Big)^\frac{1}{n}.
\end{eqnarray*}
Theorem \ref{low fractal dim} now tells us that for
\begin{displaymath}
p > \frac{4 \alpha}{n-1} = 2 
\end{displaymath}
we have
\begin{eqnarray*}
\int_{B_R} |E_S f(x)|^p H_N(x) \tcd x \!\!\!\!
& \lct & \!\!\!\! A_{\alpha}(H_N) \, \| f \|_{L^2(S)}^p \\
& \lct & \!\!\!\! N^\frac{-(n-1)}{n} \Big( \inf_{\theta \in \mbb S^{n-1}} 
         \sup_{T \in \mbb T(n-1,R,\theta)} H_N(T) \Big)^\frac{1}{n}
         \, \| f \|_{L^2(S)}^p,
\end{eqnarray*}
so that
\begin{eqnarray*}
\lefteqn{\int_{B_R} |E_S f(x)|^p \, \chi_{\{ w \leq N \}}(x) \frac{w(x)}{N} 
\tcd x} \\
& &  \lct N^\frac{-(n-1)}{n} \Big( \inf_{\theta \in \mbb S^{n-1}} 
    \sup_{T \in \mbb T(n-1,R,\theta)} \frac{w(T)}{N} \Big)^\frac{1}{n}
    \, \| f \|_{L^2(S)}^p,
\end{eqnarray*}
so that
\begin{displaymath}
\int_{B_R} |E_S f(x)|^p \, \chi_{\{ w \leq N \}}(x) w(x) \tcd x 
\lct \Big( \inf_{\theta \in \mbb S^{n-1}} 
     \sup_{T \in \mbb T(n-1,R,\theta)} w(T) \Big)^\frac{1}{n}
     \, \| f \|_{L^2(S)}^p.
\end{displaymath}

Therefore, letting $N \to \infty$, we arrive at \eqref{class thm est}. 
\end{proof}

\end{document}